\documentclass[12pt]{amsart}
\usepackage[T1]{fontenc}
\usepackage{lmodern,amsmath,amssymb,amsthm,mathtools}
\usepackage[margin=24mm]{geometry}
\usepackage{microtype,fancyhdr,enumitem,array,booktabs,needspace}
\usepackage{xcolor}
\usepackage{tikz,afterpage}
\usetikzlibrary{arrows.meta}
\usepackage[hidelinks]{hyperref}

\newtheorem{theorem}{Theorem}
\newtheorem{lemma}[theorem]{Lemma}

\newtheorem{enscomparison}[theorem]{Lemma}
\newtheorem{corollary}[theorem]{Corollary}
\theoremstyle{remark}\newtheorem{remark}[theorem]{Remark}

\newcommand{\R}{\mathbb R}\newcommand{\Z}{\mathbb Z}
\newcommand{\F}{\mathbb F_2}\newcommand{\id}{\operatorname{id}}
\newcommand{\A}{\mathcal A}\newcommand{\eps}{\varepsilon}

\begin{document}

\title[Lagrangian concordance of conormal tori]{Lagrangian concordances of conormal tori and peripheral epimorphisms of knot groups}

\author{Roman Golovko}

\begin{abstract}
We show that if there is a Lagrangian concordance from the conormal torus of a knot $K_-$ to the conormal torus of a knot $K_+$ in $ST^{\ast}\R^3$, then there is an epimorphism from the knot group of $K_+$ to that of $K_-$ which preserves the meridian and the preferred longitude up to signs and a simultaneous conjugation. When $K_-$ is non-trivial, this epimorphism is compatible, via the peripheral homomorphisms, with the isomorphism of the fundamental groups of the end tori induced by the two inclusions into the concordance. We use the extension of knot contact homology due to Ekholm--Ng--Shende.
The surjectivity follows from a degree argument. In particular, we show that the existence of Lagrangian concordances between the conormal tori in both directions implies that the knots are equivalent up to mirroring and orientation reversal. Also, if the positive end is the conormal torus of an unknot, then so is the negative end.
\end{abstract}

\address{Faculty of Mathematics and Physics, Charles University, Sokolovsk\'{a} 83, 18000 Praha 8, Czech Republic}
\email{golovko@karlin.mff.cuni.cz}
\date{\today}



\maketitle

\section{Introduction}\label{sec:introduction}
Given a smooth knot $K\subset\R^3$, recall that its unit conormal bundle (the conormal torus)
$$
\Lambda_K=\{(q,\xi)\in ST^{\ast}\R^3:q\in K,\ \xi|_{T_qK}=0\},
$$
is Legendrian in the contact cosphere bundle $ST^{\ast}\R^3$.
Smoothly isotopic knots have Legendrian isotopic conormal tori, and hence the Legendrian isotopy class of $\Lambda_K$ is an invariant of $K$. Shende proved in \cite{ShendeComplete19} that, conversely, knots with Legendrian isotopic conormal tori are smoothly isotopic up to mirroring and orientation reversal.
Later Ekholm--Ng--Shende in \cite{ENS} gave an alternative proof of this result by extending knot contact homology. Namely, from their extension one can recover the knot group together with the peripheral subgroup, which determines the knot, see \cite{GL,Wal}.

In the construction from \cite{ENS} one considers the Legendrian link obtained by adjoining the conormal of a point to $\Lambda_K$. Besides the pure and mixed complexes of the link, the construction makes use of a product defined by counting disks with two positive punctures. Using this product one can recover the group ring of the knot group. Here we investigate what happens to this construction under Lagrangian concordance.

Let $K_\pm\subset\R^3$ be smooth knots and put
$$
G_{K_\pm}=\pi_1(\R^3\setminus K_\pm).
$$
We equip $ST^{\ast}\R^3$ with the Euclidean cosphere contact form $\alpha$. 

Recall that a Lagrangian concordance from $\Lambda_{K_-}$ to $\Lambda_{K_+}$ is a properly embedded Lagrangian
$$
L\subset(\R_t\times ST^{\ast}\R^3,d(e^t\alpha))
$$
which is cylindrical over $\Lambda_{K_-}$ and $\Lambda_{K_+}$ outside a compact middle, and whose compactification is diffeomorphic to $T^2\times[0,1]$ as a cobordism.
Note that in our situation the concordance is automatically exact. Indeed, the closed one-form $(e^t\alpha)|_L$ vanishes on the cylindrical ends. Since the inclusion of the negative end induces an isomorphism on $H^1(-;\R)$, this form is exact. We write
$$
(e^t\alpha)|_L=df,\qquad f|_{L_\pm}=c_\pm.
$$
The constants $c_-$ and $c_+$ may differ.

The inclusions
$$
\iota_\pm:\Lambda_{K_\pm}\longrightarrow L
$$
are homotopy equivalences. After choosing basepoints and a connecting path in $L$ we thus obtain the isomorphism
\begin{equation}\label{eq:A}
 A=(\iota_-)_*^{-1}(\iota_+)_*:
 \pi_1(\Lambda_{K_+})\longrightarrow\pi_1(\Lambda_{K_-}),\qquad A\in GL_2(\Z).
\end{equation}
Using the Euclidean metric we identify unit conormal covectors with unit normal vectors. The map
$$
\Psi_{\epsilon,\pm}:\Lambda_{K_\pm}\longrightarrow\partial\nu_\epsilon K_\pm,
\qquad (q,u)\longmapsto q+\epsilon u^\sharp
$$
is a diffeomorphism for $\epsilon>0$ sufficiently small, where $u^\sharp$ is the metric dual of $u$. This identification of the conormal torus with the boundary of a tubular neighbourhood gives us the oriented meridian and Seifert longitude classes
$$
\widetilde m_\pm,\widetilde\ell_\pm\in\pi_1(\Lambda_{K_\pm}).
$$
Namely, $\widetilde m_\pm$ is represented by the circle fiber and $\widetilde\ell_\pm$ corresponds to the preferred longitude under $\Psi_{\epsilon,\pm}$. Denote the inclusions by
$$
i_\pm:\partial\nu_\epsilon K_\pm\hookrightarrow\R^3\setminus K_\pm.
$$
We then have the peripheral homomorphisms
$$
j_\pm=(i_\pm)_*\circ(\Psi_{\epsilon,\pm})_*:\pi_1(\Lambda_{K_\pm})\longrightarrow G_{K_\pm}.
$$
We denote the images of the two classes in the knot groups by
$$
m_\pm=j_\pm(\widetilde m_\pm),\qquad
\ell_\pm=j_\pm(\widetilde\ell_\pm).
$$
We fix the basepoints and the connecting paths throughout (changing the paths amounts to conjugating the peripheral elements simultaneously). Note that the distinction between the two kinds of classes is important: for the unknot one has $\ell_\pm=1$ in the knot group, while $\widetilde\ell_\pm\ne1$ in the fundamental group of the conormal torus.
Our main result is the following.
\begin{theorem}\label{thm:main}
Let $L$ be a Lagrangian concordance from $\Lambda_{K_-}$ to $\Lambda_{K_+}$. There is an epimorphism
$$h:G_{K_+}\twoheadrightarrow G_{K_-}$$
such that, after simultaneous conjugation,
$$h(m_+)=m_-^\eps,\qquad h(\ell_+)=\ell_-^\delta,
\qquad \eps,\delta\in\{1,-1\}.
$$
If $K_-$ is non-trivial, the construction also gives
\begin{equation}\label{eq:strong}
 h\circ j_+=j_-\circ A
\end{equation}
after the same conjugation. In particular, in this case
$$
A(\widetilde m_+)=\widetilde m_-^\eps,\qquad
A(\widetilde\ell_+)=\widetilde\ell_-^\delta.
$$
\end{theorem}

For a non-trivial $K_-$ the identity \eqref{eq:strong}, after the same conjugation, amounts to the commutativity of the following diagram:
$$
\begin{array}{ccccc}
\pi_1(\Lambda_{K_+})
&\xrightarrow[\cong]{\ (\Psi_{\epsilon,+})_*\ }&
\pi_1(\partial\nu_\epsilon K_+)
&\xrightarrow{\ (i_+)_*\ }&G_{K_+}
\\[5pt]
\big\downarrow{\scriptstyle A}&&&&\big\downarrow{\scriptstyle h}
\\[5pt]
\pi_1(\Lambda_{K_-})
&\xrightarrow[\cong]{\ (\Psi_{\epsilon,-})_*\ }&
\pi_1(\partial\nu_\epsilon K_-)
&\xrightarrow{\ (i_-)_*\ }&G_{K_-}.
\end{array}
$$
Here the horizontal compositions are the peripheral homomorphisms $j_+$ and $j_-$, respectively.

\begin{remark}
We also refer to the recent result of Asano--Okamoto \cite[Theorem 1.7]{AsanoOkamoto} concerning the existence of epimorphisms of knot groups in the setting of clean Lagrangian intersections. The methods used there are sheaf-theoretic and thus different from the one used here; their result does not cover the case of arbitrary Lagrangian concordances between conormal lifts of knots.
\end{remark}
The following two corollaries of Theorem~\ref{thm:main} are proved in Section~\ref{sec:peripheral}.
\begin{corollary}
\label{cor:both-epi}
If there are Lagrangian concordances from $\Lambda_{K_-}$ to $\Lambda_{K_+}$ and from $\Lambda_{K_+}$ to $\Lambda_{K_-}$, then the knots $K_-$ and $K_+$ are smoothly isotopic up to mirroring and orientation reversal.
\end{corollary}
\begin{corollary}\label{cor:unknot-intro}
Assume that $K_+$ is the unknot and that there is a Lagrangian concordance from $\Lambda_{K_-}$ to $\Lambda_{K_+}$. Then $K_-$ is also the unknot.
\end{corollary}

\begin{remark}
In the setting of clean Lagrangian intersections there are related results concerning the unknot due to Ganatra--Pomerleano \cite[Proposition~6.29]{GanatraPomerleano21} and Okamoto \cite[Theorem~1.3]{OkamotoClean}.
\end{remark}

Let us briefly describe the idea of the proof of Theorem~\ref{thm:main}. We start by adjoining to $L$ a concordance of a Legendrian fiber, chosen so that the primitives have the same values on the two components at each end. We then study the maps induced by the resulting cobordism on the pure and one-mixed complexes from \cite{ENS}. Using the fact that the induced maps respect the product, we obtain a unital homomorphism of the knot-group rings. We deduce a homomorphism of the knot groups and investigate its restriction to the peripheral subgroup using the coefficient map induced by $L$. Finally, we interpret the homomorphism in terms of a map of degree $\pm1$ between knot exteriors. The case when the negative end is the conormal of the unknot follows directly from abelianization.

For the proof that the maps respect the product we rely on the cobordism identity of Ekholm \cite[Lemma 3.6]{Ekh} and the associated compactness, regularity and gluing results. In Section~\ref{sec:product} we relate the disk counts at the ends to those of \cite{ENS} and derive the product identity. The energy and index computations, as well as the comparison between formal-disk gluing and gluing of boundary words with coefficients, are carried out in Appendix~\ref{app:analytic}.


\section*{Acknowledgements}
We would like to thank Russell Avdek, Georgios Dimitroglou Rizell and Yukihiro Okamoto for the very helpful discussions. The author is supported by the GAČR grant 26-20231L.

\section*{Declaration on the use of AI} 
AI tool (OpenAI’s ChatGPT) was
used while preparing this manuscript: for checking proofs, detecting errors and
inconsistencies, literature search, and implementing notational and editorial changes. 
All main ideas, constructions and results are the author’s. The author has verified all AI-assisted content and takes full responsibility for the paper.

\section{The auxiliary fiber and gradings}\label{sec:geometry}
\subsection{Auxiliary concordance and matching the primitive constants}
Let $L$ be the Lagrangian concordance in Theorem~\ref{thm:main} with primitive having end values $c_\pm$.
Consider the projection
$$
\operatorname{pr}_{\R^3}:\R_t\times ST^{\ast}\R^3\longrightarrow\R^3,
\qquad (t,q,\xi)\longmapsto q.
$$
It follows from the definition of a Lagrangian concordance that the image of $L$ under this projection is compact. We take a point $p$ outside this image and put
$$d_0=\operatorname{dist}(p,\operatorname{pr}_{\R^3}(L))>0,
\qquad \Lambda_p=ST_p^{\ast}\R^3.
$$
Note that the Legendrian fiber $\Lambda_p$ has no Reeb chords.

First, we perturb the knots $K_\pm$ by sufficiently small smooth isotopies (keeping the point $p$ fixed), so that the conormal links $\Lambda_{K_\pm}\sqcup\Lambda_p$ at the two ends are chord-generic. The induced Legendrian isotopies can be supported away from $\Lambda_p$. We concatenate $L$ with their exact Lagrangian traces in the appropriate directions, obtaining a concordance between the perturbed conormal tori. We choose the traces to be disjoint from $\R\times\Lambda_p$.

We transport the peripheral markings, basepoints, capping paths and gradings under the isotopies; in particular, the isomorphism $A$ is unchanged. For simplicity we again denote the concordance and the end knots by $L$ and $K_\pm$, respectively. From now on $c_\pm$ are the end values of a primitive of the modified concordance, and
$$
d_0=\operatorname{dist}
\bigl(p,\operatorname{pr}_{\R^3}(L)\bigr)>0.
$$
Note that $d_0$ is still positive, provided that the perturbations and the traces are chosen sufficiently small. The fiber $\Lambda_p$ has not changed. In the following construction we use the constants for the modified concordance.

We now show that one can deform the cylinder over $\Lambda_p$ so that the primitive has the desired values at its ends.

\begin{lemma}\label{lem:matching-primitives}
Let $L$ be as above, with primitive $f$ having end values $c_\pm$, and let $p\notin\operatorname{pr}_{\R^3}(L)$. There exists an exact Lagrangian concordance $P_h$ from $\Lambda_p$ to itself in $\R_t\times ST^{\ast}\R^3$, disjoint from $L$, with a primitive $f_P$ satisfying
\begin{equation}\label{eq:matching-primitives}
f_P|_{P_-}=c_-,\qquad f_P|_{P_+}=c_+.
\end{equation}
Moreover, $P_h$ is Lagrangian isotopic to the cylinder over $\Lambda_p$ relative to the ends, through concordances disjoint from $L$.
\end{lemma}

\begin{proof}
In the coordinates $(q,u)$ on the unit cosphere bundle we have
$$
ST^{\ast}\R^3=\{(q,u):|u|=1\},\qquad \alpha=u\cdot dq.
$$
Put
$$
\Delta=c_+-c_-.
$$
For $h\in C_c^\infty(\R)$ we consider the map
$$
F_h:\R\times S^2\longrightarrow\R_t\times ST^{\ast}\R^3
$$
given by
\begin{equation}\label{eq:aux-fiber}
F_h(t,u)=(t,p+h(t)u,u),\qquad P_h=\operatorname{im}F_h.
\end{equation}
Clearly $F_h$ is an embedding (the first and third coordinates recover the parameters). We compute
$$
dq=h'(t)u\,dt+h(t)\,du.
$$
Since $u\cdot du=0$ on $S^2$, we get
$$F_h^*\alpha=u\cdot\bigl(h'(t)u\,dt+h(t)\,du\bigr)=h'(t)\,dt,
\qquad F_h^*(e^t\alpha)=e^th'(t)\,dt.
$$
In particular,
$$
F_h^*\bigl(d(e^t\alpha)\bigr)
=d\bigl(e^th'(t)\,dt\bigr)
=e^t\bigl(h'(t)+h''(t)\bigr)\,dt\wedge dt=0.
$$
We conclude that $P_h$ is Lagrangian, since it is three-dimensional. Moreover, it is exact with primitive
\begin{equation}\label{eq:aux-primitive}
f_P(t)=c_-+\int_{-\infty}^t e^s h'(s)\,ds,
\qquad f_P(+\infty)-f_P(-\infty)=-\int_{\R}e^th(t)\,dt.
\end{equation}
We choose a nonzero non-negative $\chi\in C_c^\infty((0,1))$ and set
$$I=\int_0^1e^s\chi(s)\,ds>0,
\qquad h(t)=-\frac{\Delta e^{-R}}{I}\chi(t-R).
$$
We have $-\int e^th(t)\,dt=\Delta$ and $\|h\|_\infty\to0$ as $R\to+\infty$. Hence, for $R$ sufficiently large, we may assume that the support of $h$ lies above the compact middle of $L$ and that $\|h\|_\infty<d_0/2$. The projection of $P_h$ to $\R^3$ then stays within distance $d_0/2$ of $p$, and consequently $P_h\cap L=\varnothing$. Since $h$ has compact support, $P_h$ is cylindrical over $\Lambda_p$ at both ends. The identity \eqref{eq:matching-primitives} follows from \eqref{eq:aux-primitive} and the choice of $h$.

Finally, note that the family $P_{\sigma h}$, $0\le\sigma\le1$, gives the required Lagrangian isotopy from the cylinder to $P_h$.
\end{proof}

In what follows we put
$$
P=P_h,\qquad \widehat L=L\sqcup P,
$$
where $P_h$ is given by Lemma~\ref{lem:matching-primitives}. Thus at each end the primitives of the two components of $\widehat L$ agree (we do not require $c_-=c_+$), and neither of the end links has changed.

Since $P_h\cong\R\times S^2$ is simply connected, its Maslov class vanishes. Transporting the grading of the cylinder under the isotopy from the proof of Lemma~\ref{lem:matching-primitives} gives a grading of $P_h$ which agrees with that of the cylinder at both ends. We use the isotopy only for this purpose.

\subsection{Contact coordinates, coefficients and end complexes}\label{subsec:end-complexes}
In the following we view the conormal tori as Legendrian submanifolds of $J^1S^2$ via the hodograph map, which is a strict contactomorphism from $ST^{\ast}\R^3$ to $J^1S^2$.

We fix once and for all basepoints on the two conormal tori, a path in $L$ connecting them, and capping paths to all endpoints of Reeb chords. As $\iota_-$ is a homotopy equivalence, we can identify the boundary paths on $L$ with paths in the fundamental groupoid at the negative end. At an end corresponding to a knot $K$, the coefficient ring is $\F[H_1(\Lambda_K;\Z)]$: to an arc in the boundary we associate the class obtained by closing it up using the capping paths. Recall that for a torus the abelianization map $\pi_1(\Lambda_K)\to H_1(\Lambda_K;\Z)$ is an isomorphism. It follows that the coefficient map from the positive to the negative end induced by $L$ is given by
$$
\F[H_1(\Lambda_{K_+};\Z)]\longrightarrow
\F[H_1(\Lambda_{K_-};\Z)],\qquad
[\gamma]\longmapsto[A(\gamma)],
$$
where $\gamma\in\pi_1(\Lambda_{K_+})$, $A$ is the isomorphism from \eqref{eq:A}, and the brackets denote the group-ring basis element. On the fiber component the corresponding coefficients are trivial by simple connectivity. We use the fully noncommutative convention of \cite[Section 2.1]{ENS}, with the ambient relative-homology variable specialized to $1$; in particular, we keep track of the position of the coefficients in the boundary words.

The compatibility of the coefficients with the chain maps, the module structures and the product homotopy follows from the cancellation of the capping paths and ordered concatenation of the remaining arcs under gluing.

For the end complexes below we use the chord-generic links from Section~2.1, i.e. the actual ends after perturbation and adjustment of the primitive constants. The choices of almost complex structures are discussed in Section~3.2.

Let $\mathcal A$ be the fully noncommutative Legendrian contact homology differential graded algebra (DGA) over $\F$ associated to a chord-generic link $\Lambda_K\sqcup\Lambda_p$, with the conventions from \cite[Section 2.1]{ENS}.
We denote by $\mathcal A_{UV}$ the subcomplex spanned by composable words of Reeb chords and peripheral coefficients which start on $\Lambda_V$ and end on $\Lambda_U$ (our first subscript is the target).
Multiplication is given by concatenation whenever the components match and is zero otherwise. The diagonal parts of the algebra also contain the idempotents $e_K,e_p$ represented by empty words. Thus $\mathcal A_{KK}$ consists of words from the knot component to itself, whereas $\mathcal A_{Kp}$ and $\mathcal A_{pK}$ consist of words from the fiber to the knot and vice versa, respectively. As usual, a Reeb chord is called pure if both endpoints lie on the same component, and mixed otherwise.

Let $F^j\mathcal A$ be spanned by the words containing at least $j$ mixed chords, and put
$$
F^j\mathcal A_{UV}=F^j\mathcal A\cap\mathcal A_{UV}.
$$
For $j\ge0$ (even for $U=V$ and odd for $U\ne V$) we set
$$\mathcal A_{UV}^{(j)}=F^j\mathcal A_{UV}/F^{j+2}\mathcal A_{UV}.
$$
Note that we take filtered quotients, since in general the differential does not preserve the number of mixed chords. A disk with a positive mixed puncture has an odd number of negative mixed punctures, and thus at least one. It follows from the Leibniz rule that the mixed filtration is preserved. The differential is zero on coefficients and idempotents. See \cite[Section 2.1]{ENS}.

We consider the following complexes at the two ends:
$$
 C_B^\pm=\A_{KK}^{(0),\pm},\qquad
 C_M^\pm=\A_{Kp}^{(1),\pm},\qquad
 C_N^\pm=\A_{pK}^{(1),\pm},
$$
equipped with the induced differentials. In the case of a single end link we will omit the superscripts. Here $C_B$ consists of words with no mixed chords, whereas $C_M$ and $C_N$ consist of words with precisely one mixed chord, of type $p\to K$ and $K\to p$, respectively. Note that $C_B$ is an algebra, $C_M$ is a left $C_B$-module and $C_N$ is a right $C_B$-module.

Since there are no pure Reeb chords of $\Lambda_p$ and $H_1(\Lambda_p;\Z)=0$, one has $\mathcal A_{pp}^{(0)}=\F e_p$. (This is not true for $\mathcal A_{pp}$ itself, where there are also words with two or more mixed chords.) For the reconstruction of the knot-group ring it suffices to consider the above three complexes together with the product from Section~\ref{sec:product}. More precisely, we will consider the ring without unit $N\otimes_B M$, obtained from the homology modules, and then adjoin a unit to it, see Section~\ref{sec:reconstruction}.

\Needspace{15\baselineskip}
\subsection{Gradings}
\begin{lemma}[Transported gradings]\label{lem:maslov}
The Maslov class of $L$ vanishes. Extend the canonical negative-end link grading over $\widehat L$. Then there is an integer $d$ such that at the positive end we have
\begin{equation}\label{eq:opposite}
\begin{aligned}
|a|_{\rm tr}&=|a|_{\rm can}+d &&(a:p\longrightarrow K),\\
|a|_{\rm tr}&=|a|_{\rm can}-d &&(a:K\longrightarrow p),\\
|a|_{\rm tr}&=|a|_{\rm can} &&(a:K\longrightarrow K).
\end{aligned}
\end{equation}
Here ``tr'' means the grading transported through the cobordism and ``can'' means the canonical end grading defined by Ekholm--Ng--Shende \cite[Section 2.2]{ENS}. Consequently, a degree-zero cobordism map in the transported gradings has canonical degree $d$ on $C_M$, $-d$ on $C_N$, and zero on $C_B$, for the complexes defined in Section~\ref{subsec:end-complexes}.
\end{lemma}
\begin{proof}
Using the identification of the ambient symplectic manifold with $T^*\R^3\setminus0$, we fix a symplectic trivialization of its tangent bundle, and hence the squared-phase map and the corresponding infinite cyclic Maslov cover. Recall that a grading of a Lagrangian is a lift of the tangent-plane Gauss map to this cover, with the obstruction given by the Maslov class. The conormal torus $\Lambda_{K_-}$ has vanishing Maslov class, see \cite[Section 2.2]{ENS}. By the splitting $TL=\R\partial_t\oplus T\Lambda_{K_-}$ on the negative end we get
$$
\iota_-^*\mu_L=\mu_{\Lambda_{K_-}}=0.
$$
Since $L$ is a concordance, the inclusion $\iota_-$ is a homotopy equivalence, and in particular induces an isomorphism
$$\iota_-^*:H^1(L;\Z)\longrightarrow H^1(\Lambda_{K_-};\Z).
$$
It follows that $\mu_L=0$. Recall that $P$ admits the grading constructed above. Since two lifts on a connected component differ by an integer, we may choose the lifts on $L$ and $P$ to realize the canonical grading of the negative-end link.

On both ends we use the splitting $\R\partial_t\oplus T\Lambda$ with the same radial line and stabilization convention, so that there is no index shift coming from the identification of Maslov covers at the two ends.

Let us compare the resulting grading at the positive end with the canonical grading of Ekholm--Ng--Shende \cite[Section 2.2]{ENS}. The transported lifts differ from the canonical ones by some integers $k_K$ and $k_p$ on the respective components.

Consider a Reeb chord $a:i\to j$. Its index is computed using the linearized Reeb-flow path, the graded tangent planes at its endpoints and the fixed closing convention. A change of lifts amounts to inserting Maslov loops at the endpoints with opposite orientations. Using the additivity of the Maslov index we obtain
\begin{equation}\label{eq:endpoint-index}
|a|_{\rm new}-|a|_{\rm old}=k_j-k_i.
\end{equation}
Here the deck generator is chosen so that increasing the lift on the target by $1$ increases the degree of the chord by $1$. The opposite convention changes the signs of both integers, but not the local chord index or the normalization. See also the discussion preceding \cite[Proposition 2.3]{ENS}.

Put
$$
d=k_K-k_p.
$$
Applying \eqref{eq:endpoint-index} to chords of the respective types $p\to K$, $K\to p$ and $K\to K$, we obtain \eqref{eq:opposite}. The coefficients are all of degree zero. Hence the same shifts apply to the words with a single mixed chord (in general the differences telescope in a composable word).

Recall that a cobordism map goes from the positive to the negative end, where the transported grading is canonical. Thus for a rigid disk with one positive puncture at $a$ contributing the word $w$ to $\phi(a)$, we have
$$|w|_{{\rm can},-}=|w|_{{\rm tr},-}=|a|_{{\rm tr},+}.
$$
Along with \eqref{eq:opposite} this gives the statement concerning the degrees of the maps.
\end{proof}
We will see in Section~\ref{sec:shift} that when $K_-$ is non-trivial one has $d=0$; see Lemma~\ref{lem:shift}.
\Needspace{18\baselineskip}
\section{Cobordism maps and the product}\label{sec:product}
\subsection{End complexes and operations}
For the end complexes $C_B^\pm,C_M^\pm,C_N^\pm$ defined in Section~\ref{subsec:end-complexes}, the two-positive-puncture product of \cite[Section 2.3]{ENS} is
$$\mu_\pm:C_M^\pm\otimes_{\F}C_N^\pm\longrightarrow C_B^\pm,
\qquad |\mu_\pm|=-1.
$$
In this section all gradings are transported through $\widehat L$.

\begin{enscomparison}[Comparison of end disk counts]\label{lem:end-comparison}
Let $\Lambda_K\sqcup\Lambda_p$ be a chord-generic link. In the constructions of Ekholm \cite[Sections 3.3--3.4]{Ekh} and Ekholm--Ng--Shende \cite[Sections 2.1--2.3]{ENS} we use the same regular cylindrical almost complex structure, chord gradings, basepoints and capping paths. We work over $\F$ and specialize the ambient relative-homology variable to $1$.

Given a formal disk class $D$ at this end, denote its coefficient in Ekholm's end Hamiltonian by $h_D\in\F$. We denote by $W(D)$ the word obtained by reading the negative Reeb chords and peripheral coefficients along the boundary of $D$ according to the conventions of \cite{ENS}.

We have the following identities:
\begin{enumerate}[label=(\roman*),leftmargin=2em]
\item If $a$ is a pure knot chord and $w\in C_B$ is a decorated word, then
$$
[w](\partial_B a)=
\sum_{\substack{D:\ \text{unique positive puncture }a\\
\text{all negative punctures pure}\\ W(D)=w}}h_D.
$$
\item If $a$ is a mixed chord and $w$ is a decorated word in the corresponding one-mixed complex $C_M$ or $C_N$, then
$$
[w](\partial a)=
\sum_{\substack{D:\ \text{unique positive puncture }a\\
\text{exactly one negative mixed puncture}\\ W(D)=w}}h_D.
$$
All other negative punctures in this sum are pure knot punctures.
\item If $a_1:p\to K$ and $a_2:K\to p$ are mixed chords and $w\in C_B$ is a decorated word, then
$$
[w]\mu(a_1,a_2)=
\sum_{\substack{D:\ \text{positive punctures exactly }a_1,a_2\\
\text{all negative punctures pure}\\ W(D)=w}}h_D.
$$
\end{enumerate}
Here $[w]$ denotes the coefficient of $w$; all three sums are finite. In other words, the above coefficients of the end Hamiltonian give the differentials and the product from \cite{ENS} on the generators. To obtain the operations on decorated words one uses the Leibniz rule and the extensions using the module structures, respectively.
\end{enscomparison}

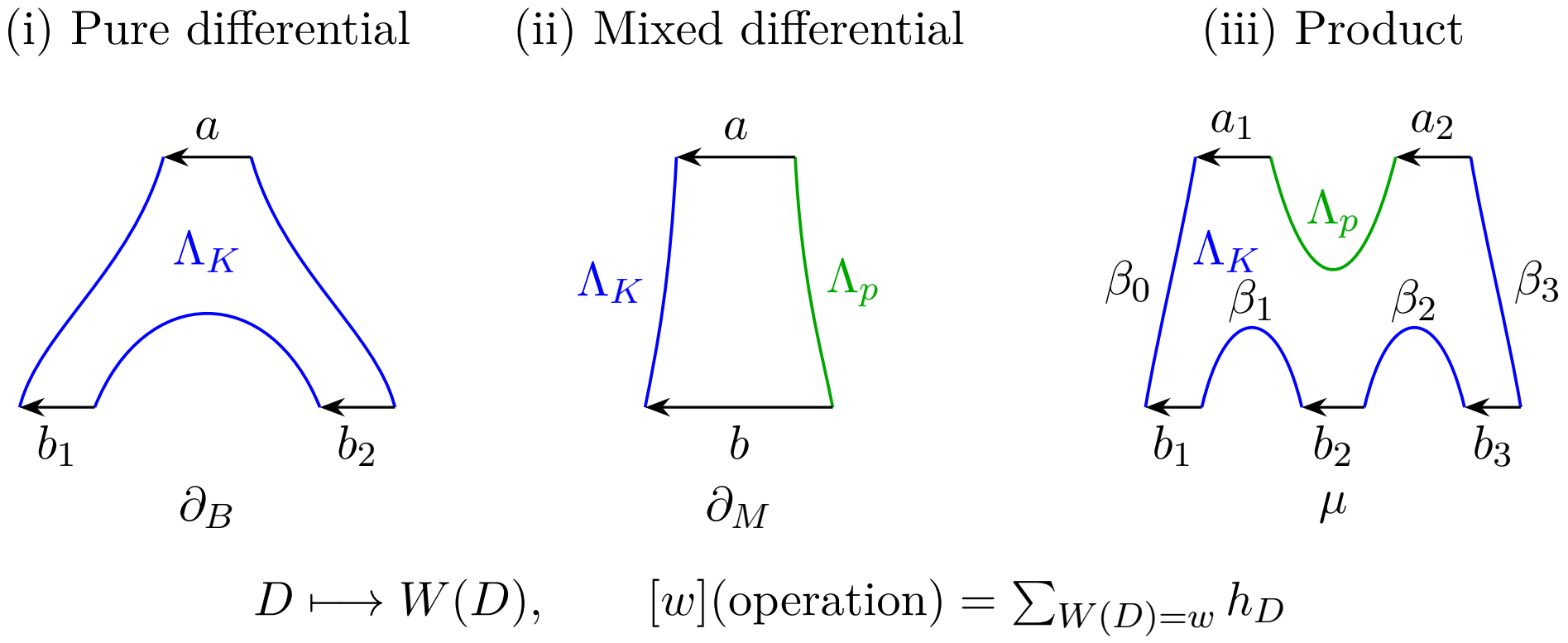
\begin{figure}[htbp]\centering
\begin{tikzpicture}[font=\small,>=Stealth,
K/.style={blue,line width=.7pt}, P/.style={green!65!black,line width=.7pt},
ch/.style={black,line width=.6pt,<-},
stitch/.style={gray,densely dashed,line width=.55pt}]
\begin{scope}[shift={(0,0)},scale=1]

\draw[K] (1.15,2) .. controls (.9,1.1) and (.15,.6) .. (0,0);
\draw[K] (3,0) .. controls (2.85,.6) and (2.1,1.1) .. (1.85,2);
\draw[K] (.6,0) .. controls (1,1) and (2,1) .. (2.4,0);
\draw[ch] (1.15,2)--(1.85,2);
\draw[ch] (0,0)--(.6,0); \draw[ch] (2.4,0)--(3,0);
\node[above] at (1.5,2) {$a$};
\node[below] at (.3,0) {$b_1$}; \node[below] at (2.7,0) {$b_2$};
\node[blue] at (1.5,1.25) {$\Lambda_K$};
\end{scope}
\begin{scope}[shift={(5,0)},scale=1]
\draw[K] (.25,2) .. controls (.2,1) and (.1,.5) .. (0,0);
\draw[P] (1.2,2) .. controls (1.25,1) and (1.4,.5) .. (1.5,0);
\draw[ch] (.25,2)--(1.2,2); \draw[ch] (0,0)--(1.5,0);
\node[above] at (.725,2) {$a$}; \node[below] at (.75,0) {$b$};
\node[blue,left] at (.15,1) {$\Lambda_K$};
\node[green!65!black,right] at (1.3,1) {$\Lambda_p$};
\end{scope}
\begin{scope}[shift={(9,0)},scale=1]
\draw[K] (.4,2) .. controls (.3,1.4) and (.1,.6) .. (0,0);
\draw[K] (3,0) .. controls (2.9,.6) and (2.7,1.4) .. (2.6,2);
\draw[P] (1,2) .. controls (1.3,.8) and (1.7,.8) .. (2,2);
\draw[ch] (.4,2)--(1,2); \draw[ch] (2,2)--(2.6,2);
\draw[ch] (0,0)--(.45,0); \draw[ch] (1.25,0)--(1.75,0); \draw[ch] (2.55,0)--(3,0);
\draw[K] (.45,0) .. controls (.65,.85) and (1.05,.85) .. (1.25,0);
\draw[K] (1.75,0) .. controls (1.95,.85) and (2.35,.85) .. (2.55,0);
\node[above] at (.7,2) {$a_1$}; \node[above] at (2.3,2) {$a_2$};
\node[below] at (.22,0) {$b_1$}; \node[below] at (1.5,0) {$b_2$}; \node[below] at (2.78,0) {$b_3$};
\node[left] at (.2,1) {$\beta_0$}; \node at (.85,.85) {$\beta_1$};
\node at (2.15,.85) {$\beta_2$}; \node[right] at (2.8,1) {$\beta_3$};
\node[green!65!black] at (1.5,1.55) {$\Lambda_p$};
\node[blue] at (.65,1.25) {$\Lambda_K$};
\end{scope}
\node at (1.5,3) {(i) Pure differential};
\node at (5.75,3) {(ii) Mixed differential};
\node at (10.5,3) {(iii) Product};
\node at (1.5,-.8) {$\partial_B$};
\node at (5.75,-.8) {$\partial_M$};
\node at (10.5,-.8) {$\mu$};
\node at (6,-1.6) {$D\longmapsto W(D),\qquad [w](\text{operation})=\sum_{W(D)=w}h_D$};
\end{tikzpicture}
\caption{Disk schematics for Lemma~\ref{lem:end-comparison}, following the drawing convention of \cite[Figure 3]{ENS}.
Blue arcs lie on $\Lambda_K$ and green arcs on $\Lambda_p$; black arrows show the positive Reeb direction.
Upper chords are positive punctures and lower chords are negative punctures.
Panel (ii) shows a term of $\partial_M$ with no pure negative punctures; exchanging the component colors gives the corresponding type for $\partial_N$.
Additional pure negative punctures may occur in all three types.
In (iii), $W(D)=\beta_0b_1\beta_1b_2\beta_2b_3\beta_3$.
Formal classes with the same ordered word are counted together modulo two.}
\label{fig:end-disks}
\end{figure}

Note that in the lemma we compare the coefficients of the end Hamiltonian, and not the differential $d^{\mathfrak f}$ defined by Ekholm on formal disks.
\begin{proof}

Since we have chosen the same almost complex structure in both constructions, the equation for the curves, the boundary condition and the asymptotics agree. Let us check admissibility in the sense of \cite[Definition 2.1]{Ekh}. In case (i) one simply considers the region cut off by a collapsing arc which does not contain the positive puncture. For (ii), note that the boundary of the disk consists of one interval on each of the two components, with precisely two mixed punctures, one positive and one negative. Hence a collapsing arc with endpoints on the same component cuts off a region which has no mixed punctures and which contains only pure negative punctures (or no punctures). The same argument applies to (iii), where both mixed punctures are positive. Conversely, an admissible disk with one of these three sets of puncture data satisfies the boundary and asymptotic conditions in the corresponding definition from \cite[Sections 2.1 and 2.3]{ENS}. The disks with more than one negative mixed puncture in (ii) disappear under the projection to the one-mixed quotient; in (iii) we consider disks all of whose negative punctures are pure. In each of the three cases we thus count the same geometric disks.

In both cases the punctured disks are taken modulo biholomorphic reparameterizations preserving the given punctures and their cyclic order, as well as modulo the $\R$-action on the symplectization. In the description of the product in \cite[Section 2.3]{ENS} the two positive punctures are placed at $1$ and $-1$; this is just a normalization, and one still quotients by the remaining domain automorphisms. The two positive punctures have different mixed types and hence are distinguished (there is no further quotient interchanging them). Recall also that the trivial strips have index zero before taking the quotient and are not counted in the end Hamiltonian. By the definition in \cite[Section 3.4]{Ekh} the disks counted in the Hamiltonian have index one before dividing out by translations. These are precisely the rigid disks in the definitions of the differential and product in \cite[Sections 2.1 and 2.3]{ENS}.

Recall the convention for the coefficients from Section~\ref{subsec:end-complexes}: to an oriented boundary arc $\gamma:x\to y$ we associate the class $[c_x*\gamma*c_y^{-1}]$, considered in $H_1(\Lambda_K)$ on the knot component and as the trivial class on the fiber component. On the torus the abelianization is an isomorphism. As in \cite[Section 2.3, Figure 3]{ENS}, we record the coefficients and negative chords in the order in which they occur on the boundary, recording each negative puncture by the corresponding chord generator, not its inverse. In particular, we do not commute coefficients past chords, and the ambient relative-homology variable is set to $1$.

Note that in passing from formal disk classes to words $W(D)$ some of the interior homotopy data may be lost. Denote by $\mathcal M_{\rm word}(\mathbf a;w)$ the moduli space of disks with prescribed positive punctures $\mathbf a$ and word $w$, and by $\mathcal M_{\rm formal}(D)$ the moduli space of disks in the formal class $D$. We thus have the decomposition
\begin{equation}\label{eq:end-dictionary}
\mathcal M_{\rm word}(\mathbf a;w)/\R
=\bigsqcup_{\substack{D\text{ with positive data }\mathbf a\\ W(D)=w}}
\mathcal M_{\rm formal}(D)/\R.
\end{equation}
For the rigid disks the finiteness of the contributing terms follows from the positive-action finiteness of the end Hamiltonian. Counting in $\F$ (i.e. disregarding the signs and taking cardinalities modulo two) now gives the identities in the lemma.

Recall that in dimension six the indices prior to taking the quotient by translations are $|a|-|w|$ for the one-positive disks and $|a_1|+|a_2|-|w|$ for the disks defining the product. Since in each case this index equals one for the disks counted, the operations have degree $-1$. We extend the identities on the generators by the Leibniz rule for the differential, and for the product by
$$\mu(Ca_1,a_2D)=C\mu(a_1,a_2)D.
$$
Since the Legendrian fiber has no pure chords and its coefficient ring is $\F$, all words with one mixed chord are of the indicated form. This finishes the proof.
\end{proof}

\subsection{Compatible geometric data}

Choose cylindrical almost complex structures $J_\pm$ on the two end symplectizations and an almost complex structure $J$ which agrees with these choices on the corresponding ends of the cobordism. We require that at spatial infinity the structures agree with a fixed reference structure as in the tame-end setup of \cite[Remark B.5]{Ekh}. Subject to these conditions we make a joint generic choice of the structures, so that the relevant moduli spaces are regular, see \cite[Section 3 and Appendix B]{Ekh}. In the construction of the end invariants from \cite[Sections 2.1--2.3]{ENS} we use the same structures. We discuss the applicability of the analytic results in Appendix~\ref{app:analytic}.

For the purpose of comparing the end invariants we first choose, at each end, a smooth ambient isotopy taking the marked pair $(K^{\rm std},p^{\rm std})$ in the braided configuration of \cite[Section 2.2]{ENS} to $(K,p)$, where the point stays disjoint from the knot. The normalized cotangent lift of the isotopy induces a Legendrian isotopy of the conormal links. We compose this with any preliminary Legendrian isotopies of Section~2.1. Along these isotopies we transport the parametrizations, peripheral markings, basepoints, capping paths, grading lifts, and the connecting path of tangent planes used for the canonical mixed grading. In particular, the meridian and preferred longitude are taken to the corresponding marked classes, and the resulting grading is the canonical one transported under the isotopy. Note that these isotopies are used only in order to identify the invariants at either end, and are unrelated to the given concordance.

Next, keeping the parametrized Legendrian link fixed, we vary the almost complex structures and the other analytic data to the regular choices above. In this step the parametrizations and peripheral markings are fixed, i.e. we have a parametrized trivial Legendrian isotopy. Applying the invariance results \cite[Propositions 2.5 and 2.13]{ENS} to the two steps, we can identify the computed end invariants with those for our choices of data. The identifications respect the gradings transported under the isotopies, the coefficients, the module structures and the product. Moreover, with the transported peripheral markings the coefficient maps are the identity. We use these identifications in Section~\ref{sec:models}.

At the cut levels we use the contact forms
$$
\alpha_\pm=e^{t_\pm}\alpha.
$$
Pulling back the almost complex structures and the rest of the data by the symplectization identification $(s,y)\mapsto(s+t_\pm,y)$ identifies the equations for curves as well as the quotients by domain automorphisms and target translations. Hence Lemma~\ref{lem:end-comparison} applies also with the rescaled contact forms.

\Needspace{13\baselineskip}
\subsection{Product compatibility}
\begin{lemma}[Product compatibility]\label{lem:product}
For the auxiliary concordance $P_h$ constructed in Lemma~\ref{lem:matching-primitives}, the disk counts induce a chain algebra map and two chain maps, respectively,
$$
\phi_B:C_B^+\longrightarrow C_B^-,
\qquad
\phi_M:C_M^+\longrightarrow C_M^-,
\qquad
\phi_N:C_N^+\longrightarrow C_N^-.
$$
The latter two maps are semilinear over $\phi_B$. The map on the coefficients of $\phi_B$ is the one induced by $A$ on the group rings. Moreover, there is a degree-zero map
$$
\kappa:C_M^+\otimes C_N^+\longrightarrow C_B^-
$$
which satisfies
\begin{equation}\label{eq:homotopy}
\phi_B\mu_++\mu_-(\phi_M\otimes\phi_N)
=\partial_-\kappa+\kappa(\partial_+\otimes1+1\otimes\partial_+).
\end{equation}
In particular, the induced homology maps preserve the product.
\end{lemma}

\begin{figure}[p]
\centering
\begin{tikzpicture}[x=.85cm,y=.85cm,font=\small,>=Stealth,
 K/.style={blue,line width=.7pt}, P/.style={green!65!black,line width=.7pt},
 chord/.style={black,line width=.7pt,<-},
 brokenchord/.style={red!80!black,line width=.8pt,<-}]
\begin{scope}[shift={(0,0)}]
\node at (1.75,4.65) {$ \phi_B\mu_+ $};

\draw[K] (.4,4) .. controls (.35,3.35) and (1.35,2.85) .. (1.4,2.2);
\draw[K] (2.1,2.2) .. controls (2.15,2.85) and (3.15,3.35) .. (3.1,4);
\draw[P] (1.1,4) .. controls (1.3,2.85) and (2.2,2.85) .. (2.4,4);
\draw[chord] (.4,4)--(1.1,4);
\draw[chord] (2.4,4)--(3.1,4);
\draw[brokenchord] (1.4,2.2)--(2.1,2.2);
\node[fill=white,inner sep=1pt] at (1.75,2.6500000000000004) {$ \mu_+ $};

\draw[K] (1.4,2) .. controls (1.35,1.4) and (.35,.8) .. (.3,.2);
\draw[K] (3.2,.2) .. controls (3.15,.8) and (2.15,1.4) .. (2.1,2);
\draw[K] (.85,.2) .. controls (1.15,1) and (2.35,1) .. (2.65,.2);
\draw[brokenchord] (1.4,2)--(2.1,2);
\draw[chord] (.3,.2)--(.85,.2); \draw[chord] (2.65,.2)--(3.2,.2);
\node at (1.75,1.25) {$ \phi_B $};
\draw[black,densely dotted,line width=.5pt] (.05,2.1)--(3.45,2.1);

\end{scope}
\begin{scope}[shift={(7,0)}]
\node at (1.75,4.65) {$ \mu_-(\phi_M\otimes\phi_N) $};

\draw[K] (0.4,4) .. controls (0.32,3.4) and (0.48000000000000004,2.8) .. (0.4,2.2);
\draw[P] (1.1,4) .. controls (1.1800000000000002,3.4) and (1.02,2.8) .. (1.1,2.2);
\draw[chord] (0.4,4)--(1.1,4);
\draw[brokenchord] (0.4,2.2)--(1.1,2.2);
\node[font=\scriptsize,inner sep=0pt] at (0.75,3.1) {$ \phi_M $};

\draw[P] (2.4,4) .. controls (2.32,3.4) and (2.48,2.8) .. (2.4,2.2);
\draw[K] (3.0999999999999996,4) .. controls (3.1799999999999997,3.4) and (3.02,2.8) .. (3.0999999999999996,2.2);
\draw[chord] (2.4,4)--(3.0999999999999996,4);
\draw[brokenchord] (2.4,2.2)--(3.0999999999999996,2.2);
\node[font=\scriptsize,inner sep=0pt] at (2.75,3.1) {$ \phi_N $};

\draw[K] (.4,2) .. controls (.35,1.35) and (1.35,0.8500000000000001) .. (1.4,0.2);
\draw[K] (2.1,0.2) .. controls (2.15,0.8500000000000001) and (3.15,1.35) .. (3.1,2);
\draw[P] (1.1,2) .. controls (1.3,0.8500000000000001) and (2.2,0.8500000000000001) .. (2.4,2);
\draw[brokenchord] (.4,2)--(1.1,2);
\draw[brokenchord] (2.4,2)--(3.1,2);
\draw[chord] (1.4,0.2)--(2.1,0.2);
\node[fill=white,inner sep=1pt] at (1.75,0.65) {$ \mu_- $};
\draw[black,densely dotted,line width=.5pt] (.05,2.1)--(3.45,2.1);

\end{scope}
\begin{scope}[shift={(0,-5.3)}]
\node at (1.75,4.65) {$ \partial_-\kappa $};

\draw[K] (.4,4) .. controls (.35,3.35) and (1.35,2.85) .. (1.4,2.2);
\draw[K] (2.1,2.2) .. controls (2.15,2.85) and (3.15,3.35) .. (3.1,4);
\draw[P] (1.1,4) .. controls (1.3,2.85) and (2.2,2.85) .. (2.4,4);
\draw[chord] (.4,4)--(1.1,4);
\draw[chord] (2.4,4)--(3.1,4);
\draw[brokenchord] (1.4,2.2)--(2.1,2.2);
\node[fill=white,inner sep=1pt] at (1.75,2.6500000000000004) {$ \kappa $};

\draw[K] (1.4,2) .. controls (1.35,1.4) and (.35,.8) .. (.3,.2);
\draw[K] (3.2,.2) .. controls (3.15,.8) and (2.15,1.4) .. (2.1,2);
\draw[K] (.85,.2) .. controls (1.15,1) and (2.35,1) .. (2.65,.2);
\draw[brokenchord] (1.4,2)--(2.1,2);
\draw[chord] (.3,.2)--(.85,.2); \draw[chord] (2.65,.2)--(3.2,.2);
\node at (1.75,1.25) {$\partial_-$};
\draw[black,densely dotted,line width=.5pt] (.05,2.1)--(3.45,2.1);

\end{scope}
\begin{scope}[shift={(7,-5.3)}]
\node at (1.75,4.65) {$ \kappa(\partial_+\otimes1) $};

\draw[K] (0.4,4) .. controls (0.32,3.4) and (0.48000000000000004,2.8) .. (0.4,2.2);
\draw[P] (1.1,4) .. controls (1.1800000000000002,3.4) and (1.02,2.8) .. (1.1,2.2);
\draw[chord] (0.4,4)--(1.1,4);
\draw[brokenchord] (0.4,2.2)--(1.1,2.2);
\node[font=\scriptsize,inner sep=0pt] at (0.75,3.1) {$ \partial_+ $};

\draw[P] (2.4,4) .. controls (2.32,3.4) and (2.48,2.8) .. (2.4,2.2);
\draw[K] (3.0999999999999996,4) .. controls (3.1799999999999997,3.4) and (3.02,2.8) .. (3.0999999999999996,2.2);
\draw[chord] (2.4,4)--(3.0999999999999996,4);
\draw[brokenchord] (2.4,2.2)--(3.0999999999999996,2.2);
\node[font=\scriptsize,inner sep=0pt] at (2.75,3.1) {$ \mathrm{id} $};

\draw[K] (.4,2) .. controls (.35,1.35) and (1.35,0.8500000000000001) .. (1.4,0.2);
\draw[K] (2.1,0.2) .. controls (2.15,0.8500000000000001) and (3.15,1.35) .. (3.1,2);
\draw[P] (1.1,2) .. controls (1.3,0.8500000000000001) and (2.2,0.8500000000000001) .. (2.4,2);
\draw[brokenchord] (.4,2)--(1.1,2);
\draw[brokenchord] (2.4,2)--(3.1,2);
\draw[chord] (1.4,0.2)--(2.1,0.2);
\node[fill=white,inner sep=1pt] at (1.75,0.65) {$ \kappa $};
\draw[black,densely dotted,line width=.5pt] (.05,2.1)--(3.45,2.1);

\end{scope}
\begin{scope}[shift={(3.5,-10.6)}]
\node at (1.75,4.65) {$ \kappa(1\otimes\partial_+) $};

\draw[K] (0.4,4) .. controls (0.32,3.4) and (0.48000000000000004,2.8) .. (0.4,2.2);
\draw[P] (1.1,4) .. controls (1.1800000000000002,3.4) and (1.02,2.8) .. (1.1,2.2);
\draw[chord] (0.4,4)--(1.1,4);
\draw[brokenchord] (0.4,2.2)--(1.1,2.2);
\node[font=\scriptsize,inner sep=0pt] at (0.75,3.1) {$ \mathrm{id} $};

\draw[P] (2.4,4) .. controls (2.32,3.4) and (2.48,2.8) .. (2.4,2.2);
\draw[K] (3.0999999999999996,4) .. controls (3.1799999999999997,3.4) and (3.02,2.8) .. (3.0999999999999996,2.2);
\draw[chord] (2.4,4)--(3.0999999999999996,4);
\draw[brokenchord] (2.4,2.2)--(3.0999999999999996,2.2);
\node[font=\scriptsize,inner sep=0pt] at (2.75,3.1) {$ \partial_+ $};

\draw[K] (.4,2) .. controls (.35,1.35) and (1.35,0.8500000000000001) .. (1.4,0.2);
\draw[K] (2.1,0.2) .. controls (2.15,0.8500000000000001) and (3.15,1.35) .. (3.1,2);
\draw[P] (1.1,2) .. controls (1.3,0.8500000000000001) and (2.2,0.8500000000000001) .. (2.4,2);
\draw[brokenchord] (.4,2)--(1.1,2);
\draw[brokenchord] (2.4,2)--(3.1,2);
\draw[chord] (1.4,0.2)--(2.1,0.2);
\node[fill=white,inner sep=1pt] at (1.75,0.65) {$ \kappa $};
\draw[black,densely dotted,line width=.5pt] (.05,2.1)--(3.45,2.1);

\end{scope}
\end{tikzpicture}
$$
\phi_B\mu_++\mu_-(\phi_M\otimes\phi_N)
=\partial_-\kappa+\kappa(\partial_+\otimes1)+\kappa(1\otimes\partial_+).
$$
\caption{The five terms of the product-compatibility identity in Lemma~\ref{lem:product}.
Each breaking is drawn directly at the matching Reeb chords: the two red segments immediately above and below the dotted line represent the same chord in the adjacent levels.
There are no connecting boundary arcs across the gap. The end level lies above the cobordism for positive-end breakings and below it for negative-end breakings.
Blue and green boundary arcs have the meanings given in Figure~\ref{fig:end-disks}; in the cobordism they lie on $L$ and $P_h$, respectively.
All chord arrows indicate the positive Reeb direction.
The last two panels show the two input breakings separately, with $\mathrm{id}$ denoting a trivial mixed strip.
The drawings show representative puncture patterns; additional pure negative punctures and rigid one-positive cobordism factors are suppressed.}
\label{fig:product-homotopy}
\end{figure}\afterpage{\clearpage}

In the case of traces of Legendrian isotopies this identity is proved in \cite[Proposition 2.12]{ENS}. Since here we are dealing with a general Lagrangian concordance, we will instead deduce the identity from \cite[Lemma 3.6]{Ekh}.
\begin{proof}
We consider disks with boundary on $\widehat L$ of the following three types:
\begin{enumerate}[label=(\roman*),leftmargin=2em,itemsep=2pt]
\item one positive pure puncture and only negative pure punctures, with boundary on $L$;
\item one positive mixed puncture, one negative mixed puncture, and otherwise negative pure punctures on $L$;
\item two positive mixed punctures of opposite directions, and otherwise negative pure punctures on $L$.
\end{enumerate}
The disks of these types are admissible, see \cite[Definition 2.1]{Ekh}. The argument is the same as in the proof of Lemma~\ref{lem:end-comparison}: in (ii) and (iii) the mixed punctures split the boundary into two intervals on the respective components. Any collapsing arc with endpoints on the same component cuts off a region with no mixed punctures and no positive punctures, so that all punctures in that region, if there are any, are pure negative ones. In (i) one considers the region not containing the positive puncture.

By Lemma~\ref{lem:matching-primitives}, the usual action identity holds for $\widehat L$, yielding the energy bound from Appendix~\ref{app:energy}. Further, by the hodograph identification with $J^1S^2$ we are in the setting of good tame ends. The regularity and compactness results from \cite[Appendix B]{Ekh} apply to the disks that we consider, see Appendix~\ref{app:regularity} for the details (in particular, disks of type (iii) cannot be multiply covered). It follows that for fixed positive punctures there are finitely many rigid disks.

Counting rigid disks of type (i) gives the map $\phi_B$ on the pure generators, which we then extend multiplicatively, using the coefficient homomorphism induced by $A$. Similarly, counting rigid disks of type (ii) gives maps $\phi_M$ and $\phi_N$ on the corresponding mixed generators. We extend these maps by
$$
\phi_M(ca)=\phi_B(c)\phi_M(a),\qquad
\phi_N(ac)=\phi_N(a)\phi_B(c).
$$
Finally, by counting rigid disks of type (iii) we obtain $\kappa$ on pairs of mixed generators, and extend by
$$
\kappa(c_1a_1,a_2c_2)
=\phi_B(c_1)\kappa(a_1,a_2)\phi_B(c_2).
$$
It follows from the index computations in Appendix~\ref{app:index} that, with respect to the transported gradings, the above four maps are all of degree zero, whereas the product at the ends has degree $-1$.

Denote by $\mathfrak f$ the potential of $\widehat L$ and by $\mathfrak h^\pm$ the end Hamiltonian operators. Recall the identity from \cite[Lemma 3.6]{Ekh}:
\begin{equation}\label{eq:master}
(\mathfrak h^++\mathfrak h^-)(\mathfrak f)=0.
\end{equation}
The identity comes from counting the boundary points of the one-dimensional moduli spaces, i.e. the broken configurations with one end disk of index one and the other factors given by rigid cobordism disks. By Lemma~\ref{lem:end-comparison} the counts at the ends give the operations of \cite[Sections 2.1 and 2.3]{ENS}. Also, as explained in Appendix~\ref{app:words}, the gluing of formal disks corresponds to substitution of the boundary words, preserving the order of the coefficients and counting with the same multiplicities. From the part of \eqref{eq:master} with one positive puncture we thus deduce that the maps $\phi_B,\phi_M,\phi_N$ are chain maps.

Next we investigate the part of \eqref{eq:master} with two positive mixed punctures. Consider a broken disk of type (iii) and remove the trivial strips. The dual graph of the resulting configuration is a tree. Denoting the number of positive punctures of a factor by $p(v)$, we get
\begin{equation}\label{eq:tree}
\sum_v\bigl(p(v)-1\bigr)=2+\#E-\#V=1.
\end{equation}
Recall that each non-constant factor has at least one positive puncture. By \eqref{eq:tree} there is precisely one vertex with two positive punctures, while the other vertices have one positive puncture. By \cite[Lemma B.6]{Ekh} all the factors are admissible. A pure positive puncture cannot occur together with another positive puncture in an admissible disk by \cite[Lemma 2.4]{Ekh}. Also, since in our case there are two Lagrangian pieces, an admissible disk can have at most two mixed punctures, see \cite[Lemma 3.3]{Ekh}. (Note that the latter statement is not true for general disks entering the full Legendrian differential; there we use the filtration by mixed chords.) Hence the vertex with two positive punctures is of type (iii) and the remaining ones are of type (i) or (ii).

For the unique non-trivial end disk there are four possibilities (see Figure~\ref{fig:product-homotopy}). If it has two positive punctures and lies at the positive end (resp. the negative end), the corresponding term is $\phi_B\mu_+$ (resp. $\mu_-(\phi_M\otimes\phi_N)$). Otherwise the disk with two positive punctures is a cobordism disk. In this case breaking at the positive end gives the term
$$\kappa(\partial_+\otimes1+1\otimes\partial_+),$$
and breaking at the negative end gives $\partial_-\kappa$. There is no contribution coming from a pure disk on the fiber, since the fiber has no pure Reeb chords. These exhaust the terms in \eqref{eq:master} with the puncture data of (iii), giving \eqref{eq:homotopy} on pairs of mixed chords.

In the case of decorated inputs $c_1a_1$ and $a_2c_2$ we use the above extension formulas and the fact that $\phi_B$ is a chain map to cancel the terms where a differential hits $c_1$ or $c_2$. Hence \eqref{eq:homotopy} holds on the entire modules, and the corresponding identity on homology follows.
\end{proof}

\section{End models and the relative grading}\label{sec:models}
Recall that the maps from Lemma~\ref{lem:product} are homogeneous with respect to the transported gradings. In order to use the description of the end invariants in terms of the knot groups we need to show that they are homogeneous of degree zero also with respect to the canonical gradings.

\subsection{Identification of the end homology}
With respect to the canonical gradings of the end links we put
$$
B_\pm=H_0(C_B^\pm),\qquad
M_\pm=H_0(C_M^\pm),\qquad
N_\pm=H_1(C_N^\pm).
$$
Recall the computations in \cite[Sections 2.2 and 4.4]{ENS}.
By a slight abuse of notation, we still denote the images of the meridian and longitude classes under the coefficient map to $B_\pm$ by $\widetilde m_\pm,\widetilde\ell_\pm$, as opposed to their images $m_\pm,\ell_\pm\in\F[G_{K_\pm}]$. When working with a single knot we omit the subscripts.
There are algebra homomorphisms
$$
\rho_\pm:B_\pm\longrightarrow\F[G_{K_\pm}]
$$
compatible with the coefficients, and identifications of the modules
\begin{equation}\label{eq:models}
M_\pm\cong \F[G_{K_\pm}],\qquad N_\pm\cong \F[G_{K_\pm}] (1-m_\pm).
\end{equation}
Namely, on coefficients we have
$$
\rho_\pm(\widetilde m_\pm)=m_\pm,\qquad
\rho_\pm(\widetilde\ell_\pm)=\ell_\pm.
$$
The module structures over $B$ are given by multiplication via $\rho$. Also,
\begin{equation}\label{eq:productmodel}
\rho(\mu(u,n))=un,\qquad \mu(1,1-m)=1-\widetilde m\quad\text{in }B.
\end{equation}
Recall that if $K$ is non-trivial then $\rho$ identifies $B$ with the subring $\F[\langle m,\ell\rangle]+\F[G_K](1-m)$, where $\F[\langle m,\ell\rangle]$ is the peripheral group ring. Note that \cite[Proposition 4.13]{ENS} applies to any knot, including the unknot: also in the proof of that proposition the map $\rho$ and its compatibility with multiplication are established for any knot. The assumption of non-triviality enters only when proving the injectivity of $\rho$. For an unknotted end we therefore still have the map $\rho$ and the above description of the two mixed modules. The subring $\F[\langle m,\ell\rangle]\subset\F[G_K]$ is the image of the group ring of the torus under $j$, and for the unknot the latter map is not injective.

The second identity in \eqref{eq:productmodel} is valid also for the unknot: in terms of the string description of \cite[Section 4.3]{ENS} it is the relation $\{1\}[1]\{1\}=\{1\}-\{\widetilde m\}$.

Finally, the following homology groups vanish:
\begin{equation}\label{eq:lower}
H_q(C_M)=0\ (q<0),\qquad H_q(C_N)=0\ (q<1).
\end{equation}
\subsection{Reduction modulo two}
Let us also explain how the integral computations from \cite[Section 4.4]{ENS} give the corresponding results over $\F$. We write $C_{B,\Z},C_{M,\Z},C_{N,\Z}$ for the complexes over $\Z$ and $B_\Z,M_\Z,N_\Z$ for their lowest-degree homology groups, in degrees $0,0,1$, respectively. The complexes are free over $\Z$, with basis given by the decorated words. Reducing the signed counts modulo two gives our complexes together with the module structures and product (see the footnote concerning orientations in \cite[Section 2.3]{ENS}).

For a free integral chain complex $C$, the universal-coefficient sequence is
$$
0\longrightarrow H_q(C)\otimes_\Z\F
\longrightarrow H_q(C\otimes_\Z\F)
\longrightarrow \operatorname{Tor}^{\Z}_1(H_{q-1}(C),\F)
\longrightarrow0.
$$
Since the integral homology of the three complexes vanishes in degrees below $0,0,1$, respectively, the Tor terms in the corresponding lowest degrees vanish. Hence we have natural isomorphisms
\begin{equation}\label{eq:basechange-homology}
B=B_\Z\otimes_\Z\F,\qquad
M=M_\Z\otimes_\Z\F,\qquad
N=N_\Z\otimes_\Z\F.
\end{equation}
The isomorphisms are compatible with the algebra structure, the module structures and the product $\mu$, since these structures are all obtained by reducing the corresponding operations on the chains. The vanishing in \eqref{eq:lower} also follows from the universal-coefficient sequence.

In order to see that the submodule descriptions also hold over $\F$, note that the quotient $\Z[G_K]/\bigl(\Z[G_K](1-m)\bigr)$ is free abelian on the cosets $g\langle m\rangle$. It follows that the inclusion $\Z[G_K](1-m)\hookrightarrow\Z[G_K]$ still gives an injection after tensoring by $\F$. Moreover, in the case of a non-trivial knot the image of the peripheral group ring in the quotient is generated by a subset of the coset basis; hence $\Z[G_K]/(\Z[\langle m,\ell\rangle]+\Z[G_K](1-m))$ is free abelian as well. This gives the asserted description of $B$ as a subring over $\F$ in the non-trivial case. For the unknot we obtain the map $\rho$ and the mixed-module isomorphisms by reduction.

\subsection{Vanishing of the relative shift}
\label{sec:shift}
\begin{lemma}\label{lem:shift}
If $K_-$ is non-trivial, the maps of Lemma~\ref{lem:product} induce maps
$$f_B:B_+\to B_-,\qquad f_M:M_+\to M_-,\qquad f_N:N_+\to N_-
$$
with the canonical gradings, compatible with the module structures and $\mu$.
\end{lemma}
\begin{proof}
By Lemma~\ref{lem:maslov} the two maps from the positive end to the negative end have canonical degrees $d$ on $C_M$ and $-d$ on $C_N$, where $d$ is as in \eqref{eq:opposite}. We will show that $d=0$ by studying the images of two classes under these maps.

Using the identifications \eqref{eq:models}, we consider the elements
$$
1\in M_+=H_0(C_M^+),\qquad
1-m_+\in N_+=H_1(C_N^+).
$$
Note that here $1$ is the class in the mixed module $M_+$ corresponding to $1\in\F[G_{K_+}]$ and not the unit of $B_+$, and $1-m_+$ is considered as a class in $N_+$. From the degrees of the maps we have
$$
\phi_{M,*}(1)\in H_d(C_M^-),\qquad
\phi_{N,*}(1-m_+)\in H_{1-d}(C_N^-).
$$
Recall from \eqref{eq:lower} that
$$
H_q(C_M^-)=0\quad(q<0),\qquad
H_q(C_N^-)=0\quad(q<1).
$$
Thus, if $d<0$ then $\phi_{M,*}(1)=0$, while if $d>0$ then $\phi_{N,*}(1-m_+)=0$.

On the other hand, by \eqref{eq:productmodel} we have
$$
\mu_+(1,1-m_+)=1-\widetilde m_+\quad\text{in }B_+
$$
by \eqref{eq:productmodel}. The homotopy identity of Lemma~\ref{lem:product} gives, on homology,
$$
\phi_{B,*}(1-\widetilde m_+)
=\mu_-\bigl(\phi_{M,*}(1),\phi_{N,*}(1-m_+)\bigr).
$$
Hence, if $d\ne0$, one of the inputs in the right-hand side vanishes and we obtain
$$\phi_{B,*}(1-\widetilde m_+)=0.
$$
Now, using the fact that on the coefficients $\phi_B$ is given by $A$, and applying $\rho_-$, we get
$$
0=\rho_-\phi_{B,*}(1-\widetilde m_+)=1-j_-A(\widetilde m_+)\quad\text{in }\F[G_{K_-}].
$$
Since $\widetilde m_+\ne1$ in the fundamental group of the torus and $A$ is an isomorphism, $A(\widetilde m_+)\ne1$. But for a non-trivial $K_-$ the peripheral homomorphism $j_-$ is injective, so that $j_-A(\widetilde m_+)\ne1$. Since the two distinct group elements are linearly independent in $\F[G_{K_-}]$, this is a contradiction. Hence $d=0$.

This proves that the maps on the mixed complexes induce $f_M:M_+\to M_-$ and $f_N:N_+\to N_-$ as claimed. The map on the pure complex already has degree zero. The compatibility with the modules and the product follows from Lemma~\ref{lem:product}.
\end{proof}

\section{Reconstruction of the group homomorphism}\label{sec:reconstruction}
In this section we explain how to deduce a homomorphism of the knot groups from the maps obtained in Lemma~\ref{lem:shift}. For this we use the reconstruction of the knot-group ring from the two mixed modules together with the product. Throughout the section we assume that $K_-$ is non-trivial.

\subsection{The augmentation ideal}
Recall from \cite[Propositions 4.15--4.17]{ENS} that the ring without unit
$$P=N\otimes_B M,\qquad
(n\otimes u)(n'\otimes u')=n\mu(u,n')\otimes u'
$$
is isomorphic to $\F[G_K](1-m)\F[G_K]$, where the isomorphism is given by $n\otimes u\mapsto nu$. Adjoining a unit, we obtain the ring isomorphism
\begin{equation}\label{eq:unitization}
\F\oplus P\cong\F[G_K],\qquad
(a,p)(b,q)=(ab,aq+bp+pq).
\end{equation}
Note that $\F[G_K](1-m)\F[G_K]$ is precisely the augmentation ideal, since the meridian normally generates the knot group (setting $m=1$ gives the quotient $\F$). The tensor products which we use here are the ordinary balanced tensor products of the homology modules, not derived tensor products.

In order to see that the reconstruction from \cite{ENS} works over $\F$ one uses \eqref{eq:basechange-homology} and the base-change isomorphism
\begin{equation}\label{eq:basechange-tensor}
(N_\Z\otimes_{B_\Z}M_\Z)\otimes_\Z\F
\cong (N_\Z\otimes_\Z\F)
 \otimes_{B_\Z\otimes_\Z\F}(M_\Z\otimes_\Z\F)
=N\otimes_B M.
\end{equation}
Note that no flatness assumption is necessary here. Moreover, since we defined multiplication using $\mu$, this is an isomorphism of rings without unit. We hence deduce from the corresponding integral ring isomorphism \cite[Proposition 4.17]{ENS} that
$$
\bigl(\Z\oplus(N_\Z\otimes_{B_\Z}M_\Z)\bigr)
 \otimes_\Z\F
\cong \Z[G_K]\otimes_\Z\F=\F[G_K],
$$
where the left-hand side is canonically identified with the unitization from \eqref{eq:unitization}. One can also see directly that the augmentation ideal over $\Z$ reduces to the one over $\F$: the augmentation sequence splits via the unit.

\subsection{The unknot model}
The reconstruction from \cite[Propositions 4.15--4.17]{ENS} works also in the case of the unknot, which we discuss here explicitly. For the unknot $U$ one has
$$
M_U=\F[m^{\pm1}],\qquad N_U=\F[m^{\pm1}](1-m).
$$
We note that in this case both actions of $B_U$ are induced by the surjective ring homomorphism
$$
\rho_U:B_U\longrightarrow\F[m^{\pm1}],
\qquad
\widetilde m\longmapsto m,\qquad
\widetilde\ell\longmapsto 1,
$$
see \cite[Proposition 4.13]{ENS}. Indeed, $m^{\pm1}$ generate $\F[m^{\pm1}]$, and the kernel of $\rho_U$ acts trivially on both modules. Thus we can take the balanced tensor product over the image of $\rho_U$ instead, and obtain
\begin{equation}\label{eq:unknot-tensor}
\begin{aligned}
N_U\otimes_{B_U}M_U
&\cong \F[m^{\pm1}](1-m)\otimes_{\F[m^{\pm1}]}\F[m^{\pm1}]\\
&\xrightarrow[\cong]{\ n\otimes u\mapsto nu\ } \F[m^{\pm1}](1-m).
\end{aligned}
\end{equation}
The last isomorphism has inverse $z\mapsto z\otimes1$. It respects the multiplications since the image of the product of $n\otimes u$ and $n'\otimes u'$ is given by
$$n\,\rho_U(\mu(u,n'))u'=n(un')u'=(nu)(n'u').
$$
As the kernel of evaluation at $m=1$ is $(1-m)\F[m^{\pm1}]$, we have the splitting
$$\F[m^{\pm1}]=\F\cdot1\oplus(1-m)\F[m^{\pm1}]
$$
as vector spaces, and the ring isomorphism after adjoining a unit is given by $(a,z)\mapsto a+z$. Thus we obtain \eqref{eq:unitization} also for $U$, without having to assume that $\rho_U$ is injective.

\subsection{From the group ring to the group}
\begin{lemma}\label{lem:ring}
The maps from Lemma~\ref{lem:shift} induce a unital algebra homomorphism
$$\widehat h=\id_{\F}\oplus(f_N\otimes f_M):\F[G_{K_+}]\longrightarrow \F[G_{K_-}].
$$
It restricts to a group homomorphism $h:G_{K_+}\to G_{K_-}$.
\end{lemma}
\begin{proof}
The semilinearity of the two mixed maps gives
$$f_N(nb)\otimes f_M(u)=f_N(n)f_B(b)\otimes f_M(u)
=f_N(n)\otimes f_M(bu),
$$
and hence $f_N\otimes f_M$ is well defined on the balanced tensor product. It is immediate from the definition of the multiplication on $P$ and the compatibility with $\mu$ that this map is multiplicative. Adjoining a unit gives the map $\widehat h$.

Recall that knot groups are locally indicable, see \cite{HS}, and in particular left-orderable. The group rings of such groups with coefficients in a field are domains with only trivial units, see \cite[Proposition 6]{RZ}. For completeness, consider two non-zero elements of the group ring with finite supports $U$ and $V$ and fix a left order on the group. Note that $\max(UV)$ and $\min(UV)$ each have a unique presentation as $uv$, $u\in U$, $v\in V$. Indeed, if $uv=\max(UV)$ then necessarily $v=\max V$ (otherwise we obtain a bigger product by changing $v$ and keeping $u$ fixed); now $u$ is determined by right cancellation. The argument for the minimum is analogous. Consequently both extrema of $UV$ survive with non-zero coefficients in the product of the two group-ring elements. In particular, the product is non-zero. If the product equals $1$, the extrema of $UV$ coincide, so $UV$, and hence both $U$ and $V$, are singletons. Since our field is $\F$, the units are thus precisely the group elements. Finally, as $\widehat h$ is unital it takes units to units, and restricting $\widehat h$ to the group gives the desired homomorphism $h$.
\end{proof}

\section{Peripheral structure and the main theorem}\label{sec:peripheral}
We now complete the proof of Theorem~\ref{thm:main}. In the case when $K_-$ is non-trivial, we first study the restriction of the homomorphism constructed in Section~\ref{sec:reconstruction} to the peripheral subgroup and then show that it is surjective by constructing a map of degree $\pm1$ between the knot exteriors.

\subsection{Peripheral transport}
\begin{lemma}\label{lem:peripheral}
After a single conjugation, $h\circ j_+=j_-\circ A$. Moreover,
$$A(\widetilde m_+)=\widetilde m_-^\eps,\qquad A(\widetilde\ell_+)=\widetilde\ell_-^\delta,
\qquad \eps,\delta\in\{1,-1\}
$$
in the abstract negative peripheral group.
\end{lemma}
\begin{proof}
Under the identifications from \eqref{eq:models} we put
$$
\begin{aligned}
f_M(1)&=x\in\F[G_{K_-}],\\
f_N(1-m_+)&=y(1-m_-)\in\F[G_{K_-}](1-m_-).
\end{aligned}
$$
For $\alpha\in\pi_1(\Lambda_{K_+})$ put
$$
\bar A(\alpha)=j_-A(\alpha).
$$
By compatibility with the product together with \eqref{eq:productmodel} we get
\begin{equation}\label{eq:key}
xy(1-m_-)=1-\bar A(\widetilde m_+).
\end{equation}
Note that $\F[G_{K_-}]/\bigl(\F[G_{K_-}](1-m_-)\bigr)$ has a basis consisting of the cosets $g\langle m_-\rangle$; indeed, the relations are precisely $g=gm_-$. Hence \eqref{eq:key} implies $\bar A(\widetilde m_+)\in\langle m_-\rangle$. Since $j_-$ is injective and $A$ is an invertible integral matrix (in particular its first column is primitive), it follows that
\begin{equation}\label{eq:slopes}
 A(\widetilde m_+)=\widetilde m_-^\eps,\qquad
 A(\widetilde\ell_+)=\widetilde m_-^b\widetilde\ell_-^\delta,
 \quad \eps,\delta\in\{1,-1\},\ b\in\Z.
\end{equation}
We can cancel $1-m_-$ on the right in \eqref{eq:key}, since it is non-zero and there are no zero divisors in $\F[G_{K_-}]$. Working over $\F$ gives $xy=1$ for $\eps=1$ and $xy=m_-^{-1}$ for $\eps=-1$. Recall that in a domain factors of a unit are units: if $xz=1$, then $(zx-1)z=0$, so $zx=1$. Thus both $x$ and $y$ are units. In particular $x$ is a group element by the argument in Lemma~\ref{lem:ring}.

Put
$$
g=\bar A(\widetilde m_+).
$$
Under the isomorphism \eqref{eq:unitization}, the element $1-m_+$ is represented by $(1-m_+)\otimes1$, and hence
\begin{equation}\label{eq:ht}
\widehat h(1-m_+)=y(1-m_-)x=x^{-1}(1-g)x.
\end{equation}
More generally, given $\alpha\in\pi_1(\Lambda_{K_+})$, the element $(1-m_+)j_+(\alpha)$ is represented by $\bigl((1-m_+)\alpha\bigr)\otimes1$, where we use the right action of the coefficient $\alpha\in B_+$ on $N_+$ (we abuse notation by denoting the image of the torus class by the same symbol). It follows from semilinearity that
$$
\widehat h((1-m_+)j_+(\alpha))=y(1-m_-)\bar A(\alpha)x
=x^{-1}(1-g)\bar A(\alpha)x.
$$
At the same time, using the multiplicativity of $\widehat h$ and \eqref{eq:ht} we get
$$
\widehat h((1-m_+)j_+(\alpha))=x^{-1}(1-g)x\,h(j_+(\alpha)).
$$
Our group ring is a domain and $1-g\ne0$, so we can cancel this factor and conclude that for every peripheral class $\alpha$ we have
$$h(j_+(\alpha))=x^{-1}\bar A(\alpha)x.
$$
After conjugating $h$ by $x$ we obtain the identity \eqref{eq:strong}. It remains to show that $b=0$ in \eqref{eq:slopes}. Namely, recall that the preferred longitude represents the trivial element in the abelianization and that $m_-$ generates $G_{K_-}^{\rm ab}\cong\Z$. The identity in \eqref{eq:strong} applied to $\widetilde\ell_+$, together with \eqref{eq:slopes}, gives $h(\ell_+)=m_-^b\ell_-^\delta$. Passing to the abelianization, we get $b=0$.
\end{proof}

\subsection{Surjectivity}
\begin{lemma}\label{lem:degree}
A homomorphism between knot groups that sends the peripheral meridian and longitude to their corresponding signed elements, up to one conjugation, is surjective.
\end{lemma}
\begin{proof}
We work with the compact oriented knot exteriors
$$
E_\pm=S^3\setminus\operatorname{int}(\nu K_\pm)
$$
instead. Note that adding the point at infinity changes neither the fundamental group nor the peripheral data; hence $h$ can be viewed as a homomorphism $\pi_1(E_+)\to\pi_1(E_-)$. Recall that a knot exterior is irreducible: a sphere in its interior bounds a ball on the side in $S^3$ which does not contain the connected tubular neighbourhood of the knot. In addition, $\pi_1(E_-)$ is infinite, since $H_1(E_-;\Z)\cong\Z$. As a consequence $E_-$ is aspherical by \cite[Corollary~3.9(a)]{Hatcher3M}, i.e. it is a $K(G_{K_-},1)$.

Choose basepoints $x_\pm\in\partial E_\pm$ for the peripheral homomorphisms. Up to conjugation we can assume that $h(m_+)=m_-^{\eps}$ and $h(\ell_+)=\ell_-^{\delta}$.

Since $E_-$ is a $K(G_{K_-},1)$, there is a based map
$$
F:E_+\longrightarrow E_-
$$
realizing $h$, see \cite[Proposition~1B.9]{HatcherAT}. Indeed, on a CW structure of $E_+$ one maps a maximal tree of the $1$-skeleton to the basepoint and the remaining edges to loops representing their images under $h$. The map extends over the two-cells since $h$ is a homomorphism and over the three-cells since $\pi_2(E_-)=0$. Next, consider the homeomorphism of the boundary tori
$$
v:\partial E_+\longrightarrow\partial E_-
$$
given by the matrix $\operatorname{diag}(\eps,\delta)$ in the meridian-longitude bases and taking $x_+$ to $x_-$. The restriction of $F$ to $\partial E_+$ and the map $v$ followed by inclusion into $E_-$ induce the same based homomorphism of fundamental groups. Hence the two maps to $E_-$ are homotopic relative to the basepoint, again by \cite[Proposition~1B.9]{HatcherAT}.

Using the homotopy extension property for the pair $(E_+,\partial E_+)$ we can assume that $F|_{\partial E_+}=v$, without changing the map on fundamental groups. By naturality of the boundary homomorphism in relative homology we have
$$\deg(F)=\deg(v)=\eps\delta=\pm1,
$$
where we have used that the boundary homomorphism $H_3(E_\pm,\partial E_\pm;\Z)\to H_2(\partial E_\pm;\Z)$ takes the relative fundamental class to the fundamental class of the boundary torus and is an isomorphism (as $H_3(E_\pm;\Z)=H_2(E_\pm;\Z)=0$).

Put
$$
H=h(G_{K_+})
$$
and consider the corresponding connected cover
$$
p:\widetilde E_-\longrightarrow E_-.
$$
Since $p^{-1}(\partial E_-)=\partial\widetilde E_-$, lifting $F$ gives a map of pairs
$$
\widetilde F:(E_+,\partial E_+)\longrightarrow
(\widetilde E_-,\partial\widetilde E_-),\qquad F=p\circ\widetilde F.
$$
Assume first that $H$ has infinite index. In this case the cover is non-compact and
$H_3(\widetilde E_-,\partial\widetilde E_-;\Z)=0$
in ordinary relative homology. One sees this by lifting a finite triangulation of $E_-$: in a relative simplicial $3$-cycle the coefficients of the consistently oriented tetrahedra agree across each interior face. Since the cover is connected and there are infinitely many tetrahedra but the chain has finite support, the coefficients all vanish. Hence $F_*[E_+,\partial E_+]=p_*\widetilde F_*[E_+,\partial E_+]=0$, in contradiction to the fact that $\deg(F)=\pm1$. Thus the index is finite, and since the degree of the covering divides $\deg(F)=\pm1$ the index has to equal one. This proves that $h$ is surjective.
\end{proof}

\subsection{Proof of the main theorem and consequences}
We are now in a position to prove Theorem~\ref{thm:main}.
\begin{proof}[Proof of Theorem~\ref{thm:main}]
If $K_-$ is non-trivial, the result follows by combining Lemmas~\ref{lem:product}--\ref{lem:degree}. Recall that in the course of the proof we used injectivity of the peripheral homomorphism only at the negative end, whereas the description of the mixed modules and the reconstruction of the knot-group ring apply to $K_+$ regardless of whether it is knotted or not.

It remains to consider the case when $K_-$ is an unknot. Using the meridian to identify $G_{K_-}$ with $\Z$, the abelianization map $G_{K_+}\twoheadrightarrow\Z$ is the required epimorphism: it takes the meridian $m_+$ to $m_-$ and the longitude $\ell_+$ to $1=\ell_-$. Note that in this case we do not claim \eqref{eq:strong}.
\end{proof}

We next prove the two corollaries of Theorem~\ref{thm:main}.

\begin{proof}[Proof of Corollary~\ref{cor:both-epi}]
Recall that knot groups are finitely generated and residually finite, and hence Hopfian, see \cite[Section 7]{BGHM}. Let $h:G_{K_+}\twoheadrightarrow G_{K_-}$ and $k:G_{K_-}\twoheadrightarrow G_{K_+}$ be the epimorphisms given by Theorem~\ref{thm:main}. The compositions $kh$ and $hk$ are automorphisms, and hence $h$ and $k$ are both isomorphisms.

If one of the knots is the unknot, the result follows from Corollary~\ref{cor:unknot-intro}. Otherwise both knot exteriors are compact, orientable, irreducible and boundary-irreducible $3$-manifolds. Also they are sufficiently large, since a Seifert surface of minimal genus is incompressible. Thus, for the peripheral-compatible isomorphism $h$ we can apply the homeomorphism theorem of Waldhausen \cite[Corollary 6.5]{Wal}.

In fact, we can keep track of the boundary marking as follows. The map of pairs $F$ constructed in Lemma~\ref{lem:degree} is a homotopy equivalence, since the exteriors are aspherical and $F_*=h$ is an isomorphism. Recall that on the boundary of the knot exterior the map is a homeomorphism with matrix $\operatorname{diag}(\eps,\delta)$. The version of Waldhausen's theorem given by Gadgil--Swarup \cite[Theorem 1]{GS}, together with the relative-boundary statement of \cite[Theorem 6.1]{Wal}, gives a homeomorphism with the prescribed boundary marking. Since this homeomorphism preserves the meridian slope, it extends over the solid-torus fillings to a homeomorphism of pairs $(S^3,K_+)$ and $(S^3,K_-)$. In other words, the knots are equivalent up to mirroring and orientation reversal. Alternatively, once one knows that the exteriors are homeomorphic, one can appeal to the result of Gordon--Luecke \cite{GL}.
\end{proof}

\begin{proof}[Proof of Corollary~\ref{cor:unknot-intro}]
By Theorem~\ref{thm:main} there is an epimorphism $\Z\twoheadrightarrow G_{K_-}$, and hence $G_{K_-}$ is infinite cyclic. It follows that $K_-$ is the unknot.
\end{proof}

\medskip
\noindent\emph{Remark.}
Note that the epimorphism which we construct depends a priori on the choice of the auxiliary fiber concordance and of the geometric data. It would be interesting to investigate the dependence on these choices and the behaviour under concatenation of concordances. We have not compared the counts of disks for the modified fiber concordance with those for the unmodified cylinder. It is also natural to ask about extensions of the result to $ST^{\ast}S^3$ and to more general cobordisms; for that one would need appropriate analogues of the construction of the disjoint auxiliary fiber and of the peripheral coefficient map.

\appendix
\section{Analytic estimates and coefficient comparison}\label{app:analytic}
Here we give a few details concerning the application of \cite[Lemma 3.6]{Ekh} to the exact Lagrangian cobordism $\widehat L=L\sqcup P_h$, with the choices of data made in Section~\ref{sec:product}. We use the compactness, regularity and gluing results from \cite[Section 3 and Appendix B]{Ekh}. What remains to check in our setting are the energy bounds, the indices and the coefficient conventions.

\subsection{Energy and finiteness}\label{app:energy}
Choose cut levels $t_-<t_+$ beyond the compact parts of both concordances (in particular beyond the support of $h$). On the ends we use the induced contact forms
$$
\alpha_\pm=e^{t_\pm}\alpha.
$$
Denote the sums of the actions of Reeb chords at the respective ends by $S_\pm$. The correction term in Stokes's formula is given by
$$C(u)=\sum_{a\text{ positive}}(f_+(\operatorname{src}(a))-f_+(\operatorname{tgt}(a)))
-\sum_{b\text{ negative}}(f_-(\operatorname{src}(b))-f_-(\operatorname{tgt}(b))).
$$
By \eqref{eq:matching-primitives} in Lemma~\ref{lem:matching-primitives}, each summand on the right-hand side vanishes. We use the energy $E_\omega$ from \cite[Appendix B.1]{Ekh} given by
$$
E_\omega(u)=\int_{\Sigma_0}u^*d(e^t\alpha)
+\int_{\Sigma_-}u^*d\alpha_-
+\int_{\Sigma_+}u^*d\alpha_+,
$$
where $\Sigma_0$ and $\Sigma_\pm$ are the portions of the domain mapping to the middle and the two ends, respectively. Thus
\begin{equation}\label{eq:energy}
E_\omega(u)=S_+-S_-\ge0.
\end{equation}
Denote by $E_0$ the integral over the middle part, by $Q_\pm$ the signed contact fluxes at the cut levels, and by $D_\pm$ the integrals of $d\alpha_\pm$ on the ends. Applying Stokes's theorem we get
$$E_0=Q_+-Q_-,\qquad D_+=S_+-Q_+,\qquad D_-=Q_--S_-.
$$
Since all three energies are non-negative, we have $0\le Q_-\le Q_+\le S_+$. In the coordinates $s_\pm=t-t_\pm$ at the ends, take non-negative cutoff functions $\varphi_\pm$ of integral one and put
$$
\psi_+(s)=\int_0^s\varphi_+(\xi)\,d\xi,\qquad
\psi_-(s)=\int_{-\infty}^s\varphi_-(\xi)\,d\xi.
$$
Again, from Stokes's theorem on the two ends we obtain
$$I_+=S_+-\int\psi_+\,u^*d\alpha_+\le S_+,
\qquad I_-=Q_--\int\psi_-\,u^*d\alpha_-\le S_+.
$$
Taking the supremum separately at each end gives
\begin{equation}\label{eq:hofer}
E_\lambda\le2S_+,\qquad E_\omega+E_\lambda\le3S_+.
\end{equation}
If needed, the above computations are done at nearby regular levels and then one passes to the limit. Note that nowhere have we assumed $c_-=c_+$. From the energy identity a disk with no positive punctures has vanishing energy and is constant. By exactness there are also no non-constant sphere or unpunctured disk bubbles.

Recall that the action $S_+-S_-$ of every disk is non-negative. Hence imposing $S_+\le B$ bounds $S_-$ by $B$. As the end Legendrians are compact and chord-generic, for a given action bound there are finitely many possible Reeb chords and a positive lower bound on their actions. In particular, there is a bound on the number of negative punctures. Using compactness and regularity as in \cite[Section 3.3]{Ekh} we conclude that the number of rigid disks (including their formal-disk labels) in such an action window is finite. The same holds for the end Hamiltonian. For formal gluing configurations and their factorizations the finiteness follows from \cite[Lemma 2.9]{Ekh}. Thus we work in the usual positive-action completion, and for fixed positive punctures the sum over the formal disk classes contributing to the word counts is finite.

\subsection{Regularity and compactification}\label{app:regularity}
We start by showing that none of the disks of types (i)--(iii) in the proof of Lemma~\ref{lem:product} can be multiply covered. Assume that for a disk $u$ of type (iii) we have a factorization $u=v\circ\pi$, where $\pi$ is a proper holomorphic branched covering of degree $d$ between the bordered punctured domains. Filling in the boundary punctures gives a covering between disks with no ramification at the boundary. Indeed, in disk coordinates the covering is given by a finite Blaschke product and on the boundary it restricts to a degree-$d$ local diffeomorphism. (Alternatively, a boundary branch point of order greater than one would map the interior half-plane to both sides of the boundary of the target.) In particular, each boundary puncture of $v$ has precisely $d$ distinct preimages.

Under the covering a positive puncture lifts to positive punctures at the same directed chord, with the same component labels. Denote by $N_{pK}^+(u)$ the number of positive punctures of type $p\to K$. We get
$$N_{pK}^+(u)=d\,N_{pK}^+(v).
$$
For a disk of type (iii) one has $N_{pK}^+(u)=1$, so $d=1$. In particular such a disk cannot be a double cover of a one-positive disk, since its two positive chords are of opposite mixed types. In the case of type (ii) we count the positive punctures in the direction of the unique positive mixed chord; again the count for $u$ equals one and hence $d=1$. For a disk of type (i) one simply counts the total number of positive punctures. Recall also that in the Euclidean cosphere bundle the Reeb chords are embedded intervals and not iterates of closed Reeb orbits.

For transversality we use the regularity result for admissible disks in \cite[Lemma B.6 and its proof]{Ekh} (the above exclusion of multiple covers is not in itself a transversality argument). The local perturbation argument uses the existence of a positive asymptotic which occurs only once, which is the case for all our disks: for type (iii), in particular, the two positive mixed chords are of different types. The result gives regularity for generic choices of the analytic data. Further, note that the contact manifold identified with $J^1S^2$ has no closed Reeb orbits, so that the ends are good. The compact middle and the standard geometry at infinity give tame ends, see \cite[Remark B.5]{Ekh}; using the energy bounds one therefore excludes escape to spatial infinity. Finally, there is no sphere bubbling by exactness.

Consider also bubbling at a boundary node (as opposed to breaking at a Reeb chord). In (ii) and (iii) the two mixed punctures cannot end up on different components of the nodal domain, since a node would then have to identify points of the two disjoint Lagrangian components. In any other splitting one of the disks would have no positive puncture. The latter is true also in (i) since there is just one positive puncture. The energy computation above excludes non-constant bubbles without positive punctures. We are thus left with breakings at Reeb chords, and the moduli spaces have the admissible broken-disk compactification giving the terms of \eqref{eq:homotopy}. In the zero-dimensional case compactness and regularity imply finiteness, also when the boundary-path labels are included. For gluing we use the result \cite[Lemma 3.6]{Ekh}.

\subsection{The Fredholm index}\label{app:index}
We compute the Fredholm index with respect to the transported gradings, initially in ambient dimension $2n$. Let a disk have $p_+$ positive and $q$ negative punctures, and put
$$
k=p_++q.
$$
We close the paths of Lagrangian tangent planes at the punctures by the negative rotations as in \cite[Section 3.1]{Ekh}, keeping the radial real line fixed. Denote the resulting loop of Lagrangian planes by $\Gamma$ and its Maslov index by $\mu_{\rm Mas}(\Gamma)$. The Riemann--Hilbert index is $n+\mu_{\rm Mas}(\Gamma)$, and taking into account the conformal variations and the quotient by the automorphisms of the domain we get
\begin{equation}\label{eq:fredholm}
\operatorname{vdim}\mathcal M
=n-3+\mu_{\rm Mas}(\Gamma)+k.
\end{equation}
Here the $k-3$ term takes into account also the automorphisms for the disks with one or two punctures.

Recall that the capped index of a chord $c$ with our contact homology conventions is
$$\nu(c)=|c|+1.$$
The contribution of a negative puncture to the Maslov index relative to the graded boundary paths is $-\nu(c)=-|c|-1$. In the case of a positive puncture the path is reversed, but the closing rotation is still negative. Note that the two closures corresponding to the same chord, one positive and one negative, give a negative half-turn in each of the $n-1$ contact complex lines, and hence their total contribution is $-(n-1)$. It follows that the contribution of the positive puncture is
$$-(n-1)-(-\nu(c))=\nu(c)-(n-1)=|c|-(n-2).
$$
Note that in the case of a trivial strip the contributions sum to $-(n-1)$, giving index zero. Since $\widehat L$ is graded with respect to the fixed ambient Maslov cover, there is no additional Maslov contribution along the boundary. Also the contributions of the connecting paths between the two components cancel, as they occur with opposite orientations. Consequently,
\begin{equation}\label{eq:maslov-punctures}
\mu_{\rm Mas}(\Gamma)
=\sum_{i=1}^{p_+}\bigl(|a_i|-(n-2)\bigr)
 -\sum_{j=1}^{q}(|b_j|+1).
\end{equation}
Using this expression in \eqref{eq:fredholm}, we get
\begin{equation}\label{eq:general-index}
\operatorname{vdim}\mathcal M
=(n-3)(1-p_+)+\sum_i|a_i|-\sum_j|b_j|,
\end{equation}
in agreement with \cite[Remark 2.10]{ENS}. The computation applies to the graded tangent boundary condition of the cobordism.

In our case $n=3$. Also the coefficients have degree zero, and thus for $p_+=2$ we have
$$\operatorname{vdim}\mathcal M_{\rm co}(a_1,a_2;w)
=|a_1|+|a_2|-|w|.
$$
Since we do not divide out by translations in a general cobordism, the rigid disks satisfy $|w|=|a_1|+|a_2|$. Thus $\kappa$ has degree zero, and is extended to decorated words by
$$\kappa(c_1a_1,a_2c_2)
=\phi_B(c_1)\kappa(a_1,a_2)\phi_B(c_2).
$$
On the other hand, when computing $\mu$ at the ends, one has to divide out by the free $\R$-action on the non-trivial disks with two positive punctures, so that rigidity amounts to having index one before taking the quotient. Hence $|w|=|a_1|+|a_2|-1$, i.e. $|\mu|=-1$. Similarly, one obtains that the maps given by disks with one positive puncture in the cobordism have degree zero and that the differential at the ends has degree $-1$. In particular all terms of \eqref{eq:homotopy} have degree $-1$.

\subsection{Ordered boundary words and gluing}\label{app:words}
In case (iii) we can distinguish the positive punctures by the types of their Reeb chords $a_1:p\to K$ and $a_2:K\to p$. Following the convention in \cite[Figure 3]{ENS}, we read off the boundary word along the knot side from $a_1$ to $a_2$. At each negative puncture we write the corresponding chord generator, not its inverse, although the boundary is traversed against the Reeb direction there. Since the homotopy of a formal disk preserves both the cyclic order of the punctures and the classes of the individual boundary arcs, we obtain a well-defined word $W(D)$. There is no cyclic ambiguity since the types of the positive punctures are distinguished.

In general the map $W$ is not injective, since information concerning the interior of a formal disk may be lost. For a finite sum of formal disks we put
$$W_*\left(\sum_D n_DD\right)
=\sum_w\left(\sum_{D:W(D)=w}n_D\right)w.
$$
Recall from the discussion above that for fixed positive input the sums in question are finite.

Let us check that the map $W_*$ is compatible with gluing. To this end we first work in the fundamental groupoid, with the chosen capping paths $c_x$ from the basepoint on the corresponding component to the chord endpoint $x$. To an oriented boundary arc $\gamma:x\to y$ we associate the class
$$g(\gamma)=[c_x*\gamma*c_y^{-1}].
$$
For two arcs $\gamma:x\to y$ and $\eta:y\to z$ we have
$$g(\gamma*\eta)
=[c_x*\gamma*c_y^{-1}*c_y*\eta*c_z^{-1}]
=g(\gamma)g(\eta).
$$
Thus, when gluing at a Reeb chord, the auxiliary capping paths cancel in pairs. Reversing the orientation of an arc inverts its coefficient, and throughout we use the convention for reading the boundary from \cite[Section 2.3, Figure 3]{ENS}. The identification of the paths with paths in the negative torus respects concatenation, while on the fiber side all the coefficients are trivial.

More explicitly, consider gluing a disk with word $\gamma_0b_1\gamma_1\cdots b_s\gamma_s$ at the negative puncture $c$ of a disk with word $u_0\beta c\beta' u_1$. The word associated to the glued disk is
$$u_0(\beta\gamma_0)b_1\gamma_1\cdots
 b_s(\gamma_s\beta')u_1.
$$
(for $s=0$ it is $u_0(\beta\gamma_0\beta')u_1$). Note that we only multiply neighbouring coefficients; we never commute a coefficient past a Reeb chord. This is precisely the substitution in the fully noncommutative algebra, with the corresponding left and right module substitutions in the case of mixed words. Arguing in the same way at the two positive punctures, we obtain the order $\phi_B(c_1)\kappa(a_1,a_2)\phi_B(c_2)$, and the corresponding order for the end product. For example, a product disk at the negative end glued to cobordism disks of words $Cb_1$ and $b_2D$ contributes $C\mu_-(b_1,b_2)D$. A differential disk of word $Cb$ glued at the positive puncture $a_1$ contributes $\phi_B(C)\kappa(b,a_2)$, whereas one of word $bD$ at $a_2$ contributes $\kappa(a_1,b)\phi_B(D)$.

Finally, concerning the multiplicities, recall that the punctures in a gluing configuration are distinguished by their positions. Indeed, a permutation of punctures which respects the cyclic order and fixes the distinguished starting puncture fixes all punctures. Thus we keep track of the positions also when the corresponding Reeb chords coincide. Specifying a term in the substitution expansion amounts to specifying the factor disks and the punctures at which to glue them, i.e. the formal gluing configuration. In particular, there is no extra factorial for identical factor disks at different slots. Different configurations giving the same word are summed modulo two. For gluing along a tree one can iterate the above argument, since both path concatenation and word substitution are associative. Summing over the gluing configurations now gives the cobordism identity expressed in terms of boundary words.

Recall that we work with $\F$-coefficients, so that there are no determinant-line or Koszul signs to consider. Of course, the orientations of boundary paths still enter into the coefficient convention. In these conventions the desired identity follows from \eqref{eq:master}. In order to work with integral coefficients one would have to choose compatible brane data and check the signs in the determinant-line gluing.


\end{document}